\documentclass[11pt]{amsart}
\usepackage[utf8]{inputenc}

\title{A countable graph without an unfriendly partition}
\author{Jan Ouborny}
\address{Universit\"at Hamburg, Department of Mathematics, Bundesstrasse 55 (Geomatikum), 20146 Hamburg, Germany}
\email{jan.ouborny@uni-hamburg.de}

\date{}


\usepackage{amsmath,amssymb,amsthm}
\usepackage{mathtools}
\usepackage{tikz}
\usetikzlibrary{positioning,decorations.pathreplacing}
\usepackage{comment}
\usepackage{enumitem}
\usepackage[colorlinks=true,linkcolor=blue!50!black,citecolor=blue!50!black,urlcolor=blue!50!black]{hyperref}

\usepackage{geometry}
\newtheorem{theorem}{Theorem}[section]
\newtheorem{lemma}[theorem]{Lemma}
\theoremstyle{remark}
\newtheorem{remark}[theorem]{Remark}

\newcommand{\one}{\mathbf{1}}
\newcommand{\zero}{\mathbf{0}}
\newcommand{\eqf}{\equiv}

\begin{document}

\begin{abstract}
An unfriendly partition of a graph is a partition of its vertex set into two classes such that every vertex has at least as many neighbours in the other class as in its own.
Every finite graph has such a partition, and Cowan and Emerson conjectured that every infinite graph has one too.
Shelah and Milner refuted this for uncountable graphs, but the countable case, known as the Unfriendly Partition Conjecture, remained open.
In this paper we describe a counterexample.

We remark that Jun Le Goh released a Lean formalization of a different counterexample on 5 December 2026.
Our counterexample was found independently and enjoys the following additional surprising property: deleting its vertices of infinite degree, which form an independent set, leaves a graph all of whose components are finite trees.
\end{abstract}

\maketitle

\section{Introduction}

All graphs are simple and undirected.
A \emph{colouring} of a graph $G$ is a map $c\colon V(G)\to\{0,1\}$.
A neighbour $w$ of a vertex $v$ is an \emph{opponent} of $v$ if $c(w)\neq c(v)$.
The vertex $v$ is \emph{happy} under $c$ if
\[
  \bigl|\{w\in N(v): c(w)\neq c(v)\}\bigr| \;\ge\; \bigl|\{w\in N(v): c(w)=c(v)\}\bigr|,
\]
where $|\cdot|$ denotes cardinality, and $c$ is an \emph{unfriendly partition} of $G$ if every vertex is happy.
Equivalently, the two colour classes partition $V(G)$ so that every vertex has at least as many neighbours in the other class as in its own.

Every finite graph has an unfriendly partition: a partition maximizing the number of edges between the two classes is unfriendly, because moving an unhappy vertex to the other class would increase this number.
A compactness argument extends this to locally finite graphs.
Cowan and Emerson~\cite{AMP} conjectured that every graph has an unfriendly partition.
Shelah and Milner~\cite{SM} constructed uncountable graphs without an unfriendly partition, and proved that every graph has an unfriendly partition into three classes.
The remaining question became known as the \emph{Unfriendly Partition Conjecture}: every countable graph has an unfriendly partition.
It has been verified for graphs with only finitely many vertices of infinite degree~\cite{AMP}, for rayless graphs~\cite{BDGS}, for graphs containing no subdivision of an infinite complete graph~\cite{Berger}, for line graphs~\cite{KPS}, and for countable graphs containing no ray that meets infinitely many vertices of finite degree and infinitely many vertices of infinite degree~\cite{AR}.
We show that the conjecture is false.

\begin{theorem}\label{thm:main}
There is a countable graph with no unfriendly partition.
Moreover, such a graph can be chosen so that its vertices of infinite degree form an independent set and its vertices of finite degree induce a forest all of whose components are finite.
\end{theorem}

By the results quoted above, every such graph contains a subdivision of $K_{\aleph_0}$, and a ray meeting infinitely many vertices of finite degree and infinitely many vertices of infinite degree.
Vertices of finite degree cannot be avoided either.
If every vertex of a countable graph has infinite degree, list every vertex infinitely often.
Processing the list, colour the current vertex if it is still uncoloured, and give one of its (infinitely many) uncoloured neighbours the opposite colour.
Finally, colour the remaining vertices arbitrarily.
Every vertex then has infinitely many opponents, so by Lemma~\ref{lem:hub} below the result is an unfriendly partition.
In the graph of Theorem~\ref{thm:main}, the vertices of finite degree span only a disjoint union of finite trees.

Unfriendly partitions have a directed analogue.
In a digraph one may count only out-neighbours: a colouring is a \emph{majority colouring} if every vertex has at least as many out-neighbours of the other colour as of its own.
Haslegrave~\cite{Has} showed that every countable acyclic digraph has a majority colouring with three colours, and Bosek and Katan~\cite{BK} constructed a countable acyclic digraph with no majority colouring in two colours.
Their proof and ours follow a common pattern, which we describe in Remark~\ref{rem:directed}.

\subsection*{Independent work.}During the preparation of this manuscript, we learned about the Lean formalization by Goh~\cite{Goh} of his proof that there is a countable graph with no unfriendly partition.
We found the proof presented here independently of his work, using ChatGPT 6.2 Astra.
Moreover, our construction yields a stronger result: surprisingly, the conjecture remains false even for graphs in which the subgraph induced by the vertices of finite degree has only finite components.

\subsection*{AI Use}
The proof of Theorem~\ref{thm:main} was found by ChatGPT 6.2 Astra, and was then reorganized, checked and rewritten by the author.

\section{Preliminaries}\label{sec:prelim}

For $\varepsilon\in\{0,1\}$ we write $\bar\varepsilon=1-\varepsilon$.
If $c$ is an unfriendly partition of $G$, then so is $1-c$.

\begin{lemma}\label{lem:hub}
Let $v$ be a vertex of infinite degree in a countable graph, and let $c$ be a colouring.
Then $v$ is happy if and only if it has infinitely many opponents.
\end{lemma}

\begin{proof}
The neighbourhood of $v$ is countably infinite.
If $v$ has only finitely many opponents, then it has infinitely many neighbours of its own colour, and $v$ is not happy.
If $v$ has infinitely many opponents, then it has $\aleph_0$ of them, which is at least the number of its neighbours of its own colour.
\end{proof}

We call the vertices of infinite degree of a graph its \emph{hubs}.
The following is the necessity half of a characterization of the graphs with independent hubs and finite components of finite-degree vertices that admit an unfriendly partition.
It is the only part of that characterization we need.

\begin{lemma}\label{lem:criterion}
Let $G$ be a countable graph, let $H$ be its set of vertices of infinite degree, and suppose that $H$ is independent and that every component of $G-H$ is finite.
If $c$ is an unfriendly partition of $G$, then for every $h\in H$ there are infinitely many components of $G-H$ that contain an opponent of $h$.
\end{lemma}

\begin{proof}
By Lemma~\ref{lem:hub}, $h$ has infinitely many opponents.
They lie in $G-H$ because $H$ is independent, and each component of $G-H$ contains only finitely many of them.
\end{proof}

\begin{remark}
Under the hypotheses of Lemma~\ref{lem:criterion} the converse also holds: a colouring $x$ of $H$ extends to an unfriendly partition if and only if every hub $h$ has, for infinitely many components $C$ of $G-H$, a colouring of $C$ that makes every vertex of $C$ happy (with $x$ fixed on $H$) and gives $h$ an opponent in $C$.
We do not need this.
Our proof exhibits, for every colouring of $H$, a hub for which all but finitely many components fail this condition.
\end{remark}

Our trees are built from vertices of finite degree whose colour is determined by the colours of all but one of their neighbours.

\begin{lemma}\label{lem:majority}
Let $c$ be a colouring and $v$ a happy vertex of finite degree, let $p$ be a neighbour of $v$ or $p=\emptyset$, and put
\[
  \sigma \;=\; \bigl|\{w\in N(v)\setminus\{p\}: c(w)=1\}\bigr| \;-\;
  \bigl|\{w\in N(v)\setminus\{p\}: c(w)=0\}\bigr|.
\]
If $\sigma\ge 2$ then $c(v)=0$, and if $\sigma\le -2$ then $c(v)=1$.
\end{lemma}

\begin{proof}
Let $\sigma\ge 2$ and suppose $c(v)=1$.
Then $v$ has at most $|\{w\in N(v)\setminus\{p\}:c(w)=0\}|+1$ opponents and at least $|\{w\in N(v)\setminus\{p\}:c(w)=1\}|$ neighbours of its own colour.
The number of opponents minus the number of neighbours of its own colour is thus at most $1-\sigma<0$, so $v$ is not happy.
The case $\sigma\le -2$ is symmetric.
\end{proof}

\section{The construction}\label{sec:construction}

We begin with an overview.
In our graph $G$ the hubs are independent and deleting them leaves finite trees.
By Lemma~\ref{lem:criterion}, it suffices to build the trees so that every colouring that makes all vertices of finite degree happy has a hub whose neighbours, in all but finitely many trees, all have the colour of the hub itself.
The vertices of the trees are controlled by Lemma~\ref{lem:majority}: if the neighbours of a vertex other than the one towards the root are biased by at least two towards one colour, the vertex must take the other colour.
So the colours of the hubs joined to a tree force colours inside it, from the leaves towards the root.
Three hubs, the \emph{anchors}, supply constants: in every colouring two of them have the same colour, and for each of the three pairs $G$ contains its own copy of the rest of the construction.
In such a copy the other hubs form an array with rows $i\ge 1$, and there is one tree $T_n$ for every $n\ge 1$, joined to the first $2n$ hubs of each of the rows $1,\dots,n$.
In all but finitely many of the trees, every neighbour of a hub of row~$i$ is the root of a \emph{port} of row~$i$, a subtree that compares the number of hubs of colour~$1$ it reads in rows $i$ and $i-1$ with a threshold, unless ports of later rows overrule the comparison.
If the ports of row~$i$ have the same colour in all but finitely many trees, every hub of row~$i$ must have the other colour.
Section~\ref{sec:proof} derives a contradiction from this by considering a single statistic of the colouring, its height.

\subsection{Gadgets}
The finite trees of our graph are gadgets attached to hubs.
Let a set of vertices, called \emph{hubs}, be given.
In our graph these will be the vertices of infinite degree.
A \emph{gadget} $D$ consists of a finite tree none of whose vertices is a hub, one vertex of this tree called the \emph{output} of $D$, and finitely many edges joining vertices of the tree to hubs.
The vertices of the tree are the \emph{vertices} of $D$.
The hubs are not vertices of $D$.
The edges of the tree and the edges to hubs are the \emph{edges} of $D$.
A \emph{copy} of $D$ is a gadget obtained from $D$ by renaming its vertices.

All our gadgets are built by a single operation.
Let $x_1,\dots,x_p$ be pairwise distinct hubs and let $Y_1,\dots,Y_q$ be gadgets, where $p,q\ge 0$.
The \emph{gate}
\[
  [x_1,\dots,x_p,Y_1,\dots,Y_q]
\]
is the gadget obtained from pairwise disjoint copies of $Y_1,\dots,Y_q$ by adding a new vertex, which is its output, and joining this vertex to the hubs $x_1,\dots,x_p$ and to the outputs of the $q$ copies.
This determines the gate up to renaming of its vertices.
The hubs and gadgets in the list are the \emph{entries} of the gate.
Their order does not matter.
The gadgets $Y_1,\dots,Y_q$ need not be distinct, and $mX$ stands for $m$ entries equal to a gadget $X$, for which the gate contains $m$ disjoint copies of $X$.

Let $v$ be a vertex of a gadget $D$.
If $v$ is not the output of $D$, then its neighbour on the path in $D$ from $v$ to the output is the \emph{reader} of $v$.
The other neighbours of $v$ are its \emph{inputs}: the hubs joined to $v$, and the vertices of $D$ whose reader is $v$.
We also say that $v$ \emph{reads} its inputs.
The vertices of $D$ whose path to the output contains $v$ form, together with their edges to hubs, a gadget with output $v$, the \emph{sub-gadget} of $D$ at $v$, in which $v$ has the same inputs as in $D$.
A \emph{copy of a gadget $X$ in $D$} is a sub-gadget of $D$ that is a copy of $X$.
A vertex reads such a copy if it reads its output.

In a gate $[x_1,\dots,x_p,Y_1,\dots,Y_q]$, the inputs of the output are the hubs $x_1,\dots,x_p$ and the outputs of the $q$ copies of $Y_1,\dots,Y_q$ from which the gate was built, and these copies are the sub-gadgets of the gate at their outputs.
Renaming preserves this, and a sub-gadget of a sub-gadget of $D$ is a sub-gadget of $D$.
Hence, if the sub-gadget of $D$ at a vertex $v$ is a copy of a gate $[x_1,\dots,x_p,Y_1,\dots,Y_q]$, then the inputs of $v$ are the hubs $x_1,\dots,x_p$ and the outputs of copies of $Y_1,\dots,Y_q$ in $D$, one copy for each of these $q$ entries.

A gadget $D$ is \emph{embedded} in a graph $G$ if $G$ contains the vertices and the edges of $D$, and every edge of $G$ at a vertex of $D$ is an edge of $D$.
The neighbours in $G$ of a vertex $v$ of $D$ are then its inputs and, unless $v$ is the output of $D$, its reader.
So Lemma~\ref{lem:majority} takes the following form.

\begin{lemma}[Gate rule]\label{lem:gate}
Let $D$ be a gadget embedded in a graph $G$, let $c$ be a colouring of $G$, and let $v$ be a vertex of $D$ that is happy under $c$.
If at least two more inputs of $v$ have colour~$1$ than colour~$0$, then $c(v)=0$.
If at least two more inputs of $v$ have colour~$0$ than colour~$1$, then $c(v)=1$.
\end{lemma}

\begin{proof}
Apply Lemma~\ref{lem:majority} with $p$ the reader of $v$, or $p=\emptyset$ if $v$ is the output of $D$.
Then $N(v)\setminus\{p\}$ is the set of inputs of $v$.
\end{proof}

Whenever a gadget $D$ embedded in a graph $G$ and a colouring $c$ of $G$ are given, we write $X\eqf\varepsilon$, for a gadget $X$ and $\varepsilon\in\{0,1\}$, if the output of every copy of $X$ in $D$ has colour $\varepsilon$.
If $X$ has no copy in $D$, this holds for both values of $\varepsilon$.

\subsection{Anchors and constants}
Let $\alpha_1,\alpha_2,\alpha_3$ be three hubs, the \emph{anchors}.
For each of the three pairs $\pi=\{a,b\}$ of anchors, let $h^\pi_{i,k}$ ($i,k\ge 1$) be further hubs forming the \emph{array} of $\pi$, with \emph{rows} $i$ and \emph{columns} $k$.
All these hubs are distinct.
For a fixed pair $\pi=\{a,b\}$ define the gadgets
\[
  \one=[a,b],\qquad \zero=[\one,\one],\qquad \neg X=[X,X]\quad\text{for a gadget }X.
\]
Thus $\one$ is a single vertex reading $a$ and $b$, the output of $\zero$ reads the outputs of two copies of $\one$, and the output of $\neg X$ reads the outputs of two copies of $X$.
If $a$ and $b$ have colour~$0$, these gadgets behave as their names suggest.

\begin{lemma}\label{lem:constants}
Let $D$ be a gadget embedded in a graph $G$, and let $c$ be a colouring of $G$ in which every vertex of $D$ is happy and $c(a)=c(b)=0$.
Then $\one\eqf 1$ and $\zero\eqf 0$.
If $X$ is a gadget with $X\eqf\varepsilon$, then $\neg X\eqf\bar\varepsilon$.
\end{lemma}

\begin{proof}
We apply Lemma~\ref{lem:gate} to the output $v$ of a copy in $D$ of the gadget in question.
For $\one$ the inputs of $v$ are $a$ and $b$, both of colour~$0$, so $c(v)=1$.
For $\zero$ they are the outputs of two copies of $\one$ in $D$, both of colour~$1$, so $c(v)=0$.
For $\neg X$ they are the outputs of two copies of $X$ in $D$, both of colour $\varepsilon$, so $c(v)=\bar\varepsilon$.
\end{proof}

\begin{remark}\label{rem:anchors}
The anchors have a counterpart in the uncountable graphs of Shelah and Milner~\cite{SM}.
A version of their example that has $\aleph_\omega$ vertices and assumes the continuum hypothesis contains a countable set $U$ of vertices such that the neighbourhoods in $U$ of the vertices of degree $\aleph_0$ generate a free ultrafilter on $U$.
For every colouring, this ultrafilter contains the set of vertices of $U$ of one of the two colours, and one may assume that this colour is~$0$.
A vertex of degree $\aleph_0$ that has all but finitely many of its neighbours in this set must then have colour~$1$, and the proof proceeds from these vertices.
So the ultrafilter yields a reference colour although the colour of no single vertex can be prescribed.
A free ultrafilter on a countable set is not generated by countably many sets, so this is not possible in a countable graph.
Our three anchors take the place of the ultrafilter.
In every colouring two of them have the same colour, and exchanging the two colours if necessary we may assume that this colour is~$0$.
The proof in Section~\ref{sec:proof} begins in this way.
The copies of $\one$ for this pair, whose outputs have colour~$1$ by Lemma~\ref{lem:constants}, then correspond to the vertices of degree $\aleph_0$ whose colour the ultrafilter determines.
\end{remark}

\subsection{Ports}
For every pair $\pi$ of anchors and every integer $n\ge 1$, the graph will contain one gadget $T^\pi_n$, which we define in this subsection.
We call $n$ the \emph{stage} of this gadget, and \emph{at stage~$n$} means in the definition of $T^\pi_n$.
The definition at stage $n$ makes no reference to other stages.

Fix a pair $\pi$ and a stage $n\ge 1$.
The definitions below depend on $\pi$ and $n$, but we mostly suppress both in the notation and write $h_{i,k}=h^\pi_{i,k}$.
For $1\le i\le n$, the \emph{window} of row $i$ is the list
\[
  W_i=(h_{i,1},\dots,h_{i,2n})
\]
of the first $2n$ hubs of row $i$.
The \emph{sample} of row $i$ is the second half of the window of the row before,
\[
  S_i=(h_{i-1,n+1},\dots,h_{i-1,2n})\qquad(2\le i\le n),
\]
except that $S_1$ consists of $n$ entries $\one$, as there is no row~$0$.
The hubs in $W_i$ and $S_i$ are pairwise distinct, since the window and the sample lie in different rows.

For $1\le t\le i\le n$ we shall define a gadget $P_{i,t}$, the \emph{port} of row $i$ with \emph{threshold} $t$.
The ports $P_{u,i}$ with $i<u\le n$ are the \emph{boosts} of row $i$, and the ports $P_{u,2i+2}$ with $2i+2\le u\le n$ are the \emph{vetoes} of row $i$.
Both depend on $i$ but not on $t$, and both lie in rows after $i$.
Some rows have none: row $n$ has neither boosts nor vetoes, and row $i$ has vetoes only if $n\ge 2i+2$.

Put $M=(n+1)^2$.
By downward recursion on $i$, we let
\begin{align*}
  P_{i,t}=\bigl[\,&W_i,\ S_i,\ (3n-2t+2)\,\one,\\
  &n\,\neg P_{u,i},\ n\,\one\quad(i<u\le n),\\
  &M\,P_{u,2i+2},\ M\,\zero\quad(2i+2\le u\le n)\,\bigr].
\end{align*}
Here $W_i$ and $S_i$ contribute their entries to the list. 
They are not themselves entries.
The second line lists $n$ entries $\neg P_{u,i}$ and $n$ entries $\one$ for each boost $P_{u,i}$ of row $i$, and the third line lists $M$ entries $P_{u,2i+2}$ and $M$ entries $\zero$ for each veto $P_{u,2i+2}$ of row $i$.
The number $3n-2t+2$ is positive because $t\le n$.
The recursion is well founded: boosts and vetoes of row $i$ lie in rows $u>i$, and their second index is at most their first, so they are defined.

The entries are chosen so that the port behaves as follows when all its vertices are happy and $a$ and $b$ have colour~$0$.
Lemma~\ref{lem:rules} makes this precise.
Let us say that a port has colour $\varepsilon$ if the outputs of all its copies in the gadget under consideration do.
Let $s$ be the number of entries of $W_i$ and $S_i$ that have colour~$1$, where the entries $\one$ of $S_1$ always count.
The first line gives the output of $P_{i,t}$ exactly $s+(3n-2t+2)$ inputs of colour~$1$ and $3n-s$ inputs of colour~$0$, a surplus of $2(s-t+1)$ inputs of colour~$1$.
The other two lines are balanced as long as all boosts and vetoes of row $i$ have colour~$1$: the $n$ negations of a boost then have colour~$0$ and cancel the $n$ entries $\one$ listed with them, and the $M$ copies of a veto cancel the $M$ entries $\zero$.
In this case the gate rule compares $s$ with the threshold: $P_{i,t}$ has colour~$0$ if $s\ge t$, and colour~$1$ if $s\le t-2$.
(If $s=t-1$, the inputs are balanced, and nothing is claimed.)
The ports of later rows can overrule this comparison.
A boost of colour~$0$ adds $2n$ to the surplus.
If all vetoes have colour~$1$, the surplus is then at least $2(n-t+1)$, which is at least $2$ because $t\le n$, so the port has colour~$0$ whatever $s$ is.
A veto of colour~$0$ subtracts $2M$ from the surplus.
This is two more than the largest surplus $2(3n+n(n-1))$ that the first two lines can produce, so the surplus is then at most $-2$ and the port has colour~$1$, whatever $s$ and the boosts are.

Finally, the \emph{stage gadget} is the gate
\[
  T_n=[P_{1,1},P_{2,1},\dots,P_{n,1}].
\]
When the stage and the pair matter we add them as indices and write $P^n_{i,t}$, $W^n_i$, $T^\pi_n$, and so on.

\subsection{The graph}
The graph $G$ has as vertices the three anchors, all hubs $h^\pi_{i,k}$, and, for every pair $\pi$ and every $n\ge 1$, the vertices of a copy of the stage gadget $T^\pi_n$, which we also denote by $T^\pi_n$.
All these copies are pairwise disjoint.
The edges of $G$ are the edges of these gadgets, so each of them is embedded in $G$.
We also write $T^\pi_n$ for the tree formed by the vertices of this gadget.
Let $H$ be the set consisting of the anchors and the hubs $h^\pi_{i,k}$.

The next lemma verifies the properties of $G$ claimed in Theorem~\ref{thm:main}.
Its last part, which Lemma~\ref{lem:fail} uses, links hubs and ports: in $T^\pi_n$ with $n\ge k$, the hub $h^\pi_{i,k}$ is joined to ports of row~$i$ only.
For $k/2\le n<k$ the hub also belongs to the sample of row $i+1$ and is read by ports of that row as well, but these are only finitely many stages.

\begin{lemma}\label{lem:structure}
\begin{enumerate}
\item[\rm(i)] $G$ is a countable simple graph.
\item[\rm(ii)] $H$ is the set of vertices of infinite degree of $G$, and $H$ is independent.
\item[\rm(iii)] The components of $G-H$ are the trees $T^\pi_n$, and each of them is finite.
\item[\rm(iv)] Let $n\ge k$.
  The neighbours of $h^\pi_{i,k}$ in $T^\pi_n$ are exactly the outputs of the copies of the ports $P^n_{i,t}$, $1\le t\le i$, in $T^\pi_n$.
  There are none if $i>n$.
  Moreover, $h^\pi_{i,k}$ has no neighbour outside $\bigcup_{n\ge 1}T^\pi_n$.
\end{enumerate}
\end{lemma}

\begin{proof}
(iv) By induction, starting from the output, the sub-gadget of a stage gadget at any of its vertices is a copy of one of the gates used in its definition: the stage gadget itself, a port, the negation of a boost, $\one$ or $\zero$.
The hubs joined to this vertex are the hub entries of that gate.
The hub $h_{i,k}=h^\pi_{i,k}$ is such an entry only at the stages of the pair $\pi$, and there only as an entry of a window or a sample.
At stage $n$ it is an entry of the window $W^n_i$ if and only if $i\le n$ and $k\le 2n$, and of the sample $S^n_{i+1}$ if and only if $i+1\le n$ and $n+1\le k\le 2n$.
If $n\ge k$, the second case does not occur.
The gates used at stage $n$ that have $h_{i,k}$ as an entry are then the ports $P^n_{i,t}$, $1\le t\le i$, if $i\le n$, and there are none if $i>n$.
This proves (iv).

(ii) For $n\ge\max(i,k)$ the gadget $T^\pi_n$ contains a copy of $P^n_{i,1}$, an entry of $T_n$, so by (iv) $h^\pi_{i,k}$ has a neighbour in $T^\pi_n$.
Hence $h^\pi_{i,k}$ has infinite degree.
An anchor $a$ belongs to a pair $\pi$, and an entry $\one=[a,b]$ of $P^n_{1,1}$ gives $a$ a neighbour in every tree $T^\pi_n$, so $a$ has infinite degree as well.
Every other vertex lies in one of the finite trees $T^\pi_n$ and is joined to finitely many hubs, so it has finite degree.
Every edge has an end in some $T^\pi_n$, so $H$ is independent.

(iii) The edges of $G-H$ are the edges of the trees $T^\pi_n$.
Each of these trees is finite, and distinct ones are disjoint and not joined by edges.

(i) $G$ is the union of the countable set $H$ and countably many finite gadgets.
A vertex of a gadget is joined to each hub at most once, because the hub entries of a gate are pairwise distinct: the window and the sample of a port lie in different rows, and $a\neq b$ in $\one=[a,b]$.
So $G$ is simple.
\end{proof}

\section{The stage gadget}\label{sec:forcing}

Throughout this section, $c$ is an unfriendly partition of $G$ and $\pi=\{a,b\}$ is a pair of anchors with $c(a)=c(b)=0$.
We fix a stage $n\ge 1$ and suppress $\pi$ and $n$.
The stage gadget $T_n$ is embedded in $G$ and all its vertices are happy, so Lemmas~\ref{lem:gate} and~\ref{lem:constants} apply with $D=T_n$.
Accordingly, for a gadget $X$ and $\varepsilon\in\{0,1\}$, we write $X\eqf\varepsilon$ if the output of every copy of $X$ in $T_n$ has colour $\varepsilon$.

We show that the ports of $T_n$ behave as announced in Section~\ref{sec:construction} (Lemma~\ref{lem:rules}), and derive two consequences (Lemmas~\ref{lem:quiet} and~\ref{lem:stage}).
Lemmas~\ref{lem:structure} and~\ref{lem:stage} are the properties of $T_n$ on which Section~\ref{sec:proof} relies.

For $1\le i\le n$ let $K_i$ be the number of hubs in the window $W_i$ coloured~$1$, and let
\[
  s_1=K_1+n,\qquad s_i=K_i+\bigl|\{h\in S_i: c(h)=1\}\bigr|\quad(2\le i\le n).
\]
The output of every copy of a port of row $i$ in $T_n$ has $3n$ inputs from $W_i$ and $S_i$: the hubs in $W_i$ and $S_i$ and, for $i=1$, the outputs of $n$ copies of $\one$.
By Lemma~\ref{lem:constants}, exactly $s_i$ of these inputs have colour~$1$.
For $i\ge 2$ the hubs in $S_i$ belong to $W_{i-1}$, so
\begin{equation}\label{eq:sbound}
  s_i\le K_i+K_{i-1}\qquad (2\le i\le n).
\end{equation}

From here on we use the definition of the ports only through the following three rules and through the indices of the boosts and vetoes of a row.
Each rule gives a condition on $s_i$ and on the colours of the boosts and vetoes of row~$i$ under which a port of row~$i$ must have a certain colour.
A veto of colour~$0$ gives the port colour~$1$, whatever $s_i$ and the boosts are~(R1).
If all vetoes have colour~$1$, the port has colour~$0$ as soon as $s_i$ reaches its threshold or some boost has colour~$0$~(R2).
If all boosts have colour~$1$, the port has colour~$1$ when $s_i$ is at least two below its threshold~(R3).
Note that (R2) and (R3) can be applied to a row only once its vetoes, or its boosts, are known to have colour~$1$.

\begin{lemma}[Port rules]\label{lem:rules}
Let $1\le t\le i\le n$.
\begin{enumerate}
\item[\rm(R1)] If some veto of row $i$ is $\eqf 0$, then $P_{i,t}\eqf 1$.
\item[\rm(R2)] If every veto of row $i$ is $\eqf 1$, and either $s_i\ge t$ or some boost of row $i$ is $\eqf 0$, then $P_{i,t}\eqf 0$.
\item[\rm(R3)] If every boost of row $i$ is $\eqf 1$, and $s_i\le t-2$, then $P_{i,t}\eqf 1$.
\end{enumerate}
\end{lemma}

\begin{proof}
Let $v$ be the output of a copy of $P_{i,t}$ in $T_n$, and let $\sigma$ be the number of inputs of $v$ of colour~$1$ minus the number of inputs of $v$ of colour~$0$.
By Lemma~\ref{lem:constants}, the outputs of all copies of $\one$ have colour~$1$ and those of all copies of $\zero$ have colour~$0$.
We go through the three lines of the definition of $P_{i,t}$.
Of the $3n$ inputs of $v$ from $W_i$ and $S_i$, exactly $s_i$ have colour~$1$, and $v$ reads $3n-2t+2$ further copies of $\one$.
Together these inputs contribute $s_i-(3n-s_i)+(3n-2t+2)=2(s_i-t+1)$ to $\sigma$.
Next, $v$ reads $n(n-i)$ copies of boost negations $\neg P_{u,i}$, of which, say, $f$ have outputs of colour~$1$, and $n(n-i)$ further copies of $\one$.
Together they contribute $2f$.
Finally, $v$ reads the copies of vetoes, of which, say, $e$ have outputs of colour~$0$, and as many copies of $\zero$ as copies of vetoes.
Together they contribute $-2e$.
Hence
\[
  \sigma=2\,(s_i-t+1+f-e).
\]
We use $0\le s_i\le 3n$ and $0\le f\le n(n-i)\le n(n-1)$.

(R1) The $M$ copies of this veto read by $v$ have outputs of colour~$0$, so $e\ge M$.
With $t\ge 1$ we get $\sigma/2\le 3n+n(n-1)-M=-1$, so $\sigma\le -2$ and $c(v)=1$ by Lemma~\ref{lem:gate}.

(R2) Here $e=0$.
If $s_i\ge t$, then $\sigma/2\ge 1+f\ge 1$.
If $P_{u,i}\eqf 0$ for some boost, then by Lemma~\ref{lem:constants} the $n$ copies of $\neg P_{u,i}$ read by $v$ have outputs of colour~$1$, so $f\ge n$ and $\sigma/2\ge 1-t+n\ge 1$.
In both cases $\sigma\ge 2$, and $c(v)=0$.

(R3) By Lemma~\ref{lem:constants} the outputs of all copies of boost negations have colour~$0$, so $f=0$ and $\sigma/2\le s_i-t+1\le -1$.
Thus $c(v)=1$.

Since the copy was arbitrary, the lemma follows.
\end{proof}

To apply the port rules we must know which ports of later rows have colour~$0$.
We describe this in terms of the \emph{height} of the stage,
\[
  \mu=\max_{1\le i\le n}\,\min(i,K_i),
\]
an integer with $0\le\mu\le n$.
Thus $\mu$ is the largest integer $d\ge 0$ such that some row $i\ge d$ has at least $d$ hubs of colour~$1$ in its window.
If $K_i\ge d$, then (R2) can give the ports $P_{i,t}$ with $t\le d$ colour~$0$, and these ports exist only for $d\le i$.
This is the reason for taking the minimum with $i$.
If $\mu<u\le n$, then $\min(u,K_u)\le\mu<u$, and hence
\begin{equation}\label{eq:height}
  K_u\le\mu\qquad(\mu<u\le n).
\end{equation}

We first show that ports with a threshold of at least $2\mu+2$ have colour~$1$.
A row after $\mu$ has at most $\mu$ hubs of colour~$1$ in its window by~\eqref{eq:height}, so a port of a row $i\ge 2\mu+2$ counts at most $2\mu$ of them, in its window and its sample together.
This is two below the threshold, as (R3) requires.
The sample is also the reason why the vetoes of row~$i$ have threshold $2i+2$: with this choice the vetoes of every row from $\mu$ on lie in the tail just described, so these rows are not affected by their vetoes, and (R2) becomes available for them.

\begin{lemma}[Quiet tail]\label{lem:quiet}
$P_{i,t}\eqf 1$ whenever $2\mu+2\le t\le i\le n$.
In particular, every veto of a row $r\ge\mu$ is $\eqf 1$.
\end{lemma}

\begin{proof}
We use downward induction on $i$.
Let $2\mu+2\le t\le i\le n$, and assume the assertion for all rows after $i$.
Since $i\ge 2$, the sample $S_i$ consists of hubs, and since $i-1\ge 2\mu+1>\mu$, both $K_i$ and $K_{i-1}$ are at most $\mu$ by~\eqref{eq:height}.
By~\eqref{eq:sbound}, $s_i\le 2\mu\le t-2$.
Every boost $P_{u,i}$ of row $i$ has $2\mu+2\le i<u\le n$, so $P_{u,i}\eqf 1$ by induction.
Now (R3) gives $P_{i,t}\eqf 1$.
The vetoes of a row $r\ge\mu$ are the ports $P_{u,2r+2}$ with $2r+2\le u\le n$, and $2r+2\ge 2\mu+2$.
\end{proof}

We can now locate the ports of colour~$0$.
Their source is a row $w$ attaining the maximum in the definition of $\mu$.
Its vetoes have colour~$1$ by Lemma~\ref{lem:quiet}, and it has at least $\mu$ hubs of colour~$1$ in its window, so (R2) gives its ports with threshold at most $\mu$ colour~$0$.
Among these ports, $P_{w,2i+2}$ is a veto of row $i$ whenever $2i+2\le\mu$, which gives (a) below, and $P_{w,\mu}$ is a boost of row $\mu$ unless $w=\mu$, which gives (b).
Part~(c) is (R2) once more, for the row after $\mu$.
The lemma says nothing about the rows $i<\mu$ with $2i+2>\mu$, nor about the rows after $\mu+1$.
They will not be needed.
Section~\ref{sec:proof} uses (a) when the heights of the stages are unbounded, and (b) and (c) when they are bounded.
There, (c) will be applied when every entry of the sample $S_{\mu+1}$ has colour~$1$: then $s_{\mu+1}\ge n\ge\mu+1$, so by (c) all ports of row~$\mu+1$ have colour~$0$.

\begin{lemma}[Stage lemma]\label{lem:stage}
Let $1\le i\le n$.
\begin{enumerate}
\item[\rm(a)] If $2i+2\le\mu$, then $P_{i,t}\eqf 1$ for all $1\le t\le i$.
\item[\rm(b)] If $i=\mu$, then $P_{i,t}\eqf 0$ for all $1\le t\le i$.
\item[\rm(c)] If $i=\mu+1$ and $s_i\ge i$, then $P_{i,t}\eqf 0$ for all $1\le t\le i$.
\end{enumerate}
\end{lemma}

\begin{proof}
Let $w$ be a row with $\min(w,K_w)=\mu$, so that $\mu\le w\le n$ and $K_w\ge\mu$.
Every veto of row $w$ is $\eqf 1$ by Lemma~\ref{lem:quiet}, and $s_w\ge K_w\ge\mu$.
So (R2) gives
\begin{equation}\label{eq:witness}
  P_{w,t}\eqf 0\qquad(1\le t\le\mu).
\end{equation}

(a) Since $2i+2\le\mu\le w$, the port $P_{w,2i+2}$ is a veto of row $i$, and it is $\eqf 0$ by~\eqref{eq:witness}.
So (R1) gives $P_{i,t}\eqf 1$ for all $1\le t\le i$.

(b) If $w=\mu$, the assertion is~\eqref{eq:witness}.
If $w>\mu$, then $P_{w,\mu}$ is a boost of row $\mu$, and it is $\eqf 0$ by~\eqref{eq:witness}.
Every veto of row $\mu$ is $\eqf 1$ by Lemma~\ref{lem:quiet}, so (R2) gives $P_{\mu,t}\eqf 0$ for all $1\le t\le\mu$.

(c) Every veto of row $i$ is $\eqf 1$ by Lemma~\ref{lem:quiet}, and $s_i\ge i\ge t$ for all $1\le t\le i$.
So (R2) gives $P_{i,t}\eqf 0$.
\end{proof}

\section{Proof of Theorem~\ref{thm:main}}\label{sec:proof}

By Lemma~\ref{lem:structure}, the graph $G$ of Section~\ref{sec:construction} is countable and simple, its vertices of infinite degree form the independent set $H$, and the components of $G-H$ are finite trees.
It remains to show that $G$ has no unfriendly partition.

Suppose that $c$ is an unfriendly partition of $G$.
Two of the three anchors have the same colour.
Replacing $c$ by $1-c$ if necessary, we may assume that they have colour $0$.
Let $\pi$ be this pair.
We work in the array of $\pi$, write $h_{i,k}=h^\pi_{i,k}$ and $T_n=T^\pi_n$, and apply Section~\ref{sec:forcing} to every stage $n$, now indicating the stage by a superscript.

Section~\ref{sec:forcing} dealt with a single tree and used only that the vertices of this tree are happy.
The hubs of the array enter only through the next lemma: if the ports of a row have the same colour in all but finitely many trees, then the hubs of this row all have the other colour.

\begin{lemma}\label{lem:fail}
Let $i\ge 1$ and $\varepsilon\in\{0,1\}$, and suppose that there is an $N\ge i$ such that $P^n_{i,t}\eqf\varepsilon$ in $T_n$ for all $n\ge N$ and all $1\le t\le i$.
Then every hub in row $i$ has colour $\bar\varepsilon$.
\end{lemma}

\begin{proof}
Suppose that $c(h_{i,k})=\varepsilon$.
For $n\ge\max(N,k)$, all neighbours of $h_{i,k}$ in $T_n$ have colour $\varepsilon$ by Lemma~\ref{lem:structure}(iv).
Hence every opponent of $h_{i,k}$ lies in one of the finitely many trees $T_n$ with $n<\max(N,k)$.
These trees are components of $G-H$ by Lemma~\ref{lem:structure}(iii), contradicting Lemma~\ref{lem:criterion}.
\end{proof}

To apply Lemma~\ref{lem:fail} to a row, we need the same part of Lemma~\ref{lem:stage} to apply to it at all large stages.
Which part applies depends on the height of the stage, so we look at how this height changes with~$n$.

For $n\ge 1$ let $\mu_n$ be the height of stage~$n$.
For $1\le i\le n$ the window $W^n_i$ is part of $W^{n+1}_i$, so $K^n_i\le K^{n+1}_i$.
Hence $\mu_n\le\mu_{n+1}$ for all $n$, and we define the \emph{height} of $c$ as
\[
  m=\sup_{n\ge 1}\,\mu_n\in\mathbb{N}\cup\{\infty\}.
\]
Equivalently, $m$ is the largest integer $d\ge 0$ such that some row $i\ge d$ contains at least $d$ hubs of colour~$1$, and $m=\infty$ if there is no largest such $d$.
Indeed, for an integer $d\ge 1$ we have $\mu_n\ge d$ for some $n$ if and only if some row $i\ge d$ contains at least $d$ hubs of colour~$1$, since any $d$ such hubs lie in the window $W^n_i$ for all large~$n$.

If $m=\infty$, every row eventually falls under Lemma~\ref{lem:stage}(a), and the array has no hub of colour~$1$ at all.
If $m<\infty$, the heights are eventually equal to $m$.
Then the ports of row~$m$ eventually have colour~$0$ by Lemma~\ref{lem:stage}(b), so all hubs of row~$m$ have colour~$1$ by Lemma~\ref{lem:fail}.
The samples of row $m+1$ lie in row $m$, so the ports of row $m+1$ then have colour~$0$ by Lemma~\ref{lem:stage}(c).
So the hubs of row $m+1$ have colour~$1$ as well, and then the height is at least $m+1$.

\subsubsection*{Case $m=\infty$}
Some hub $h_{i,k}$ has colour~$1$, since $\mu_n\ge 1$ for some $n$.
Choose $N$ such that $\mu_N\ge 2i+2$, and let $n\ge N$.
Then $2i+2\le\mu_n\le n$, so Lemma~\ref{lem:stage}(a) gives $P^n_{i,t}\eqf 1$ for all $1\le t\le i$.
By Lemma~\ref{lem:fail}, every hub in row $i$ has colour~$0$, contradicting $c(h_{i,k})=1$.

\subsubsection*{Case $m<\infty$}
As the $\mu_n$ are integers and nondecreasing, there is an $N\ge m+1$ such that $\mu_n=m$ for all $n\ge N$.

If $m\ge 1$, then Lemma~\ref{lem:stage}(b) gives $P^n_{m,t}\eqf 0$ for all $n\ge N$ and all $1\le t\le m$.
By Lemma~\ref{lem:fail}, every hub in row $m$ has colour~$1$.

Now let $n\ge N$.
The sample $S^n_{m+1}$ consists of $n$ hubs of row $m$, all of colour~$1$, if $m\ge 1$, and of $n$ entries $\one$ if $m=0$.
In either case $s^n_{m+1}\ge n\ge m+1$, so Lemma~\ref{lem:stage}(c) gives $P^n_{m+1,t}\eqf 0$ for all $1\le t\le m+1$.
By Lemma~\ref{lem:fail}, every hub in row $m+1$ has colour~$1$.
But then $K^N_{m+1}=2N\ge m+1$, and hence $\mu_N\ge m+1$, contradicting $\mu_N=m$.

Both cases lead to a contradiction, so $G$ has no unfriendly partition.
This completes the proof of Theorem~\ref{thm:main}. \qed

\begin{remark}\label{rem:directed}
As mentioned in the introduction, the proof of Bosek and Katan~\cite{BK} for digraphs and ours follow a common pattern.
A colouring is read as a truth assignment relative to reference vertices (a sink in their case, two anchors of the same colour in ours), and finite gadgets evaluate logical formulas.
A vertex of infinite degree must take the colour opposite to the value on which almost all of the gadgets it sees agree.
The contradiction comes from a diagonal argument in which the value at each index is governed by the values at all later indices.
The difficulty in the undirected setting is that every edge counts at both ends.
A vertex of a gadget is also joined to its reader, which is why the gate rule requires a bias of at least two.
The edges along which a hub passes its colour to the trees are the same edges that decide whether the hub itself is happy, whereas in a digraph these two roles can be kept apart.
Finally, an undirected graph has no sink to serve as a reference, so we use three anchors.
\end{remark}

\bibliographystyle{amsplain}
\bibliography{ref}

\end{document}